\documentclass[reqno,11pt]{amsart}
\usepackage{amsmath,amsfonts,amssymb,amsthm}
\usepackage{mathrsfs}
\usepackage{xcolor}
 
 \allowdisplaybreaks
\numberwithin{equation}{section}

\def\be{\begin{equation}}
\def\ee{\end{equation}}

\def\R{{\mathbb R}}

\def\bal{\begin{aligned}}
\def\eal{\end{aligned}}
\def\proofof#1{\begin{proof}[Proof of #1]}
\def\step#1#2{\noindent{\underline{\it Step~#1.}}\emph{ #2}\\}
\usepackage{mathtools}
\mathtoolsset{showonlyrefs}

\usepackage[colorlinks=true,citecolor=red,linkcolor=blue,urlcolor=blue]{hyperref}

\theoremstyle{plain}
\newtheorem{lemma}{Lemma}[section]
\newtheorem{proposition}[lemma]{Proposition}
\newtheorem{theorem}[lemma]{Theorem}
\newtheorem{corol}[lemma]{Corollary}

\newtheorem{remark}[lemma]{Remark}

\begin{document}

\title[Global propagation of momentum moments for the relativistic Vlasov--Poisson system]
{\small Global propagation of momentum moments for the relativistic Vlasov--Poisson system}
\author{Zhaopeng Wang}
\thanks{School of Mathematics and Statistics, Beijing Institute of Technology, Beijing 100081, China.\newline Email: \texttt{zpwang@bit.edu.cn}}
\hypersetup{
  pdftitle={Global propagation of momentum moments for the relativistic Vlasov--Poisson system},
  pdfauthor={Zhaopeng Wang},
  pdfsubject={Global propagation of momentum moments for the relativistic Vlasov--Poisson system},
  pdfkeywords={Relativistic Vlasov--Poisson system, momentum moments, Coulomb force, global solutions}
}

\begin{abstract}
This paper extends the Lions–Perthame theory of moment propagation to the three-dimensional repulsive relativistic Vlasov–Poisson system. For every $k>1$, we prove that nonnegative bounded and integrable initial data with finite $k$-th momentum moment admit a global weak solution whose moment remains bounded on every finite time interval and which is unique for generic initial data. The proof combines heat kernel estimates with the relative motion of particle pairs to control the Coulomb interaction.
\end{abstract}
\maketitle

\noindent\textbf{Keywords.} relativistic Vlasov--Poisson system, momentum moments, Coulomb force, global solutions.

\medskip
\noindent\textbf{2020 Mathematics Subject Classification.} 35Q83, 35B45, 35D30

\section{Introduction}

\subsection{Physical background}

The Vlasov--Poisson system is a fundamental kinetic model for collisionless particle systems. It describes the evolution of a particle distribution under a self-consistent force generated by the distribution itself. Depending on the sign of the interaction, the system describes either an electrostatic plasma with repulsive Coulomb forces or a self-gravitating system with attractive forces. Its relativistic counterpart incorporates the relativistic relation between particle momentum and velocity and provides a kinetic description of both relativistic plasmas and collisionless self-gravitating matter.

In units where the particle mass and the speed of light are one, a particle with momentum $p\in\R^3$ has relativistic energy $\langle p\rangle=\sqrt{1+|p|^2}$ and velocity $\widehat p=p/\langle p\rangle$. We consider the three-dimensional relativistic Vlasov--Poisson system
\begin{equation}\label{eq:RVP}
\left\{
\begin{aligned}
&\partial_t f+\widehat p\cdot\nabla_x f+E\cdot\nabla_p f=0,
\qquad f|_{t=0}=f_0,
\quad (t,x,p)\in[0,\infty)\times\R^3\times\R^3,\\
&E=-\nabla U,\qquad -\Delta U=\gamma\rho,
\qquad \rho(t,x)=\int_{\R^3}f(t,x,p)\,dp.
\end{aligned}
\right.
\end{equation}
Here $f(t,x,p)\geq0$ is the particle density in phase space, $\rho$ is the spatial density, $U=U(t,x)$ is the self-consistent potential, and $E=E(t,x)$ is the force field. The parameter $\gamma=\pm1$ determines the sign of the interaction: $\gamma=1$ corresponds to the repulsive plasma case, while $\gamma=-1$ corresponds to the attractive gravitational case. Throughout this paper, we focus on the repulsive case $\gamma=1$.

The relativistic velocity law has two important consequences. Every particle moves at a speed strictly below the speed of light, while its momentum can be arbitrarily large. Thus a bound on the particle speed does not provide a bound on its momentum. This distinction is intrinsic to the relativistic model.

The relativistic Vlasov--Poisson system possesses a natural conserved total energy consisting of the particle energy and the electrostatic field energy. More precisely, for smooth solutions,
\begin{equation}\label{eq:energy}
\mathcal E(t):=\iint_{\R^6}\langle p\rangle\,f(t,x,p)\,dx\,dp+\frac{\gamma}{2}\int_{\R^3}|E(t,x)|^2\,dx=\mathcal E(0).
\end{equation}
In the repulsive case $\gamma=1$, both contributions are nonnegative, and the particle energy is therefore uniformly bounded by the initial total energy.

The relativistic Vlasov--Poisson system has attracted considerable attention over the past decades. In the repulsive case, Glassey and Schaeffer established global classical existence for spherically symmetric and certain cylindrically symmetric solutions \cite{GlasseySchaeffer1985,GlasseySchaeffer2001}. X. Wang further extended the global existence theory to classes of large data with radial or cylindrical symmetry \cite{WangJSP2023}. 
Recently, Huang, Wu, and Xiong \cite{HuangWuXiong2026} resolved the longstanding global classical existence problem for the three-dimensional repulsive relativistic Vlasov–Poisson system without smallness or symmetry assumptions. Their result covers all nonnegative smooth compactly supported initial data and extends to a broader class allowing infinite total mass and kinetic energy. 

The attractive case has a different behavior. Glassey and Schaeffer \cite{GlasseySchaeffer1985} showed that smooth spherically symmetric solutions with negative total energy may develop a finite-time singularity. Had\v zi\'c and Rein \cite{HadzicRein2007} proved global existence and nonlinear stability for a class of spherically symmetric, dynamically accessible perturbations of suitable steady states. Kiessling and Tahvildar-Zadeh \cite{KiesslingTahvildarZadeh2008} obtained further global existence criteria for spherically symmetric solutions. In addition, Lemou, M\'ehats and Rapha\"el \cite{LemouMehatsRaphael2008} established a self-similar blow-up regime that is stable under spherically symmetric perturbations.

For $k\geq0$, we define the momentum moments
\[
 M_k(t)=\iint_{\R^6}\langle p\rangle^k f(t,x,p)\,dx\,dp.
\]
In the repulsive case, conservation of the total energy provides a uniform bound on $M_1(t)$ for all time. A natural question is whether this control can be extended to higher moments. More precisely, if $M_k(0)$ is finite for some $k>1$, does there exist a global weak solution to system \eqref{eq:RVP} for which the same moment remains bounded on every finite time interval, without assuming the finiteness of any higher-order initial moments? This is a moment propagation problem for a collisionless kinetic equation.

\subsection{Moment propagation}

The study of moment propagation for system \eqref{eq:RVP} is closely connected with the corresponding theory for the classical Vlasov–Poisson system. For the classical Vlasov–Poisson system, the particle velocity is denoted by $v$, and the system in three dimensions is given by
\begin{equation}\label{eq:VP}
\left\{
\begin{aligned}
&\partial_t f+v\cdot\nabla_x f+E\cdot\nabla_v f=0,\\
&E=-\nabla U,\qquad -\Delta U=\rho,
\qquad \rho(t,x)=\int_{\R^3}f(t,x,v)\,dv.
\end{aligned}
\right.
\end{equation}
In the classical setting, the global existence and regularity theory was developed through a series of fundamental works \cite{BardosDegond1985,Batt1977,Horst1981a,Horst1981b,LionsPerthame1991,Pfaffelmoser1992,Schaeffer1991}. These works laid the foundation for the global theory of the three-dimensional Vlasov--Poisson system.

An important approach to the global regularity theory for the classical Vlasov-Poisson system is based on the propagation of velocity moments. Lions and Perthame \cite{LionsPerthame1991} established the propagation of moments of order $k>3$ and used these estimates to obtain global classical solutions. The underlying idea is that bounds on sufficiently high velocity moments yield improved spatial integrability of the particle density through kinetic interpolation. The Poisson equation then provides corresponding estimates on the electric field, which allow one to control the growth of particle velocities along characteristics and continue the classical solution globally. In their work, Lions and Perthame also raised the question of whether the propagation result could be extended to the range $k>2$, which is the natural energy range of the classical system.

Gasser, Jabin and Perthame \cite{GasserJabinPerthame2000} subsequently obtained propagation for $k>2$ under additional assumptions on the initial spatial moments and the free-transport density. Pallard \cite{Pallard2012} later established corresponding propagation results without additional spatial moment assumptions for $k>2$ in the whole space and for $k>14/3$ in the periodic setting. The periodic threshold was subsequently improved by Chen and Chen \cite{ChenChen2019} to $k>3$, and by Z. Wang \cite{WangCriticalDensity2026} to $k>2$ for the repulsive system.

The relativistic Vlasov--Poisson system differs from its classical counterpart in the relation between particle energy and momentum. In the classical system, the kinetic energy is quadratic in the velocity and thus controls the second-order velocity moment. In the relativistic system, the particle energy grows only linearly with the momentum at large momentum, so that the energy controls only the first-order momentum moment. Consequently, the natural range of moment propagation changes from $k>2$ in the classical case to $k>1$ in the relativistic case. X. Wang \cite{WangJSP2023} asked whether the global existence result of Lions-Perthame extends to the three-dimensional relativistic Vlasov--Poisson system.

Compared with the classical Vlasov--Poisson system, moment propagation for the relativistic system has received less attention. For the three-dimensional Coulomb interaction, Leopold and Saffirio \cite{LeopoldSaffirio2023} established local propagation of integer-order momentum moments for $k\geq3$. In \cite{WangLocalMoments2026}, the author established local propagation for every real order $k\geq5/2$.

The local propagation result for $k\geq5/2$ relies on the space-time density estimate developed in  \cite{WangCriticalDensity2026}, based on Serre's compensated-integrability theory \cite{Serre2019}. Due to the degeneracy of the relativistic velocity map, this estimate requires a weighted kinetic tensor involving the $5/2$-moment. However, the density estimate depends on the $5/2$-moment over the time interval under consideration. When combined with the moment inequality, it leads to a superlinear dependence on the unknown moment. This allows a local-in-time bootstrap but does not provide a global-in-time bound.

This paper develops a new approach to establish the global propagation of every momentum moment of order $k>1$ for the three-dimensional repulsive relativistic Vlasov–Poisson system. This extends the Lions–Perthame moment propagation theory \cite{LionsPerthame1991} to the relativistic setting.

\subsection{Main ideas and results}

Our approach starts directly from the force term in the moment equation. Rather than estimating the spatial density first, we express the electric field as the sum of the contributions from source particles and study the interaction between pairs of particles. The key observation is that the Coulomb force depends on the spatial separation of two particles, while the evolution of this separation is governed by their relative velocity. This allows us to exploit the relative motion of particle pairs to obtain estimates that are not available from spatial density bounds alone.

The relativistic velocity map makes the choice of spatial scale particularly delicate, since particles with very different momenta may have nearly identical velocities. To account for this degeneracy, for $\varepsilon>0$ and $p,q\in\R^3$, we introduce the momentum-dependent distance
\begin{equation}\label{eq:pair-distance}
 d(p,q)=\frac{1}{\varepsilon\langle p\rangle\langle q\rangle|\widehat p-\widehat q|^2}.
\end{equation}
We use this distance to split the Coulomb force into short-range and long-range parts. For the short-range part, heat-kernel square functions control the spatial convolutions, and a spherical-cap estimate controls the integral over momentum directions. For the long-range part, we follow the relative motion of the two particles and construct an auxiliary function whose derivative along their joint characteristics controls the Coulomb interaction. These two estimates provide complementary bounds on the two parts of the force.

Combining the short-range and long-range estimates yields an integral inequality for the momentum moments. The remaining field contribution is controlled by the time integral of $\int_{\R^3}\rho(t,x)|E(t,x)|\,dx$. We first apply the same particle-pair estimate at the first-moment level. The energy conservation law for the repulsive system then provides a bound on the time integral over every finite interval. Returning to an arbitrary moment order $k>1$, we obtain an integrable coefficient in the moment inequality and close the estimate by Gronwall's inequality.

We are now in a position to state our main result.

\begin{theorem}\label{thm:main}
Let $k>1$ and let $0\leq f_0\in L^1(\mathbb R^6)\cap L^\infty(\mathbb R^6)$ satisfy
\[
 \iint_{\mathbb R^6}\langle p\rangle^k f_0(x,p)\,dx\,dp<\infty.
\]
Then there exists a global weak solution $f\in C(\mathbb R_+;L^\infty(\mathbb R^6)\text{-}w^*)$ to system~\eqref{eq:RVP} such that, for every $T>0$,
\[
 \sup_{0\leq t\leq T} \iint_{\mathbb R^6}\langle p\rangle^k f(t,x,p)\,dx\,dp<\infty.
\]
\end{theorem}

\begin{corol}\label{cor:generic-uniqueness}
Fix $k>1$ and define
\[
X_k:=\left\{f_0\geq0:
\iint_{\mathbb R^6}\langle p\rangle^k
f_0(x,p)\,dx\,dp<\infty\right\}.
\]
There exists a dense $G_\delta$ subset $\mathcal G_k\subset X_k$ such that, for every
$f_0\in\mathcal G_k\cap L^\infty(\mathbb R^6)$, the weak solution constructed in Theorem~\ref{thm:main} is unique.
\end{corol}

The moment estimates also provide an alternative proof of global classical existence for nonnegative \(C_c^1\) data, previously established in greater generality by  \cite{HuangWuXiong2026}.

\begin{corol} \label{cor:classical}
For every nonnegative initial datum $f_0\in C_c^1(\R^6)$, the three-dimensional repulsive relativistic Vlasov--Poisson system has a unique global classical solution.
\end{corol}

\begin{remark}\label{rem:uniform-momentum-support}
The proof of Corollary~\ref{cor:classical}, given at the end of Section~\ref{sec:moment-propagation}, follows the usual continuation argument for the nonrelativistic system, with momentum in place of
velocity. Let
\[
  P_f(t)=\sup\bigl\{|p|:(x,p)\in\operatorname{supp}f(t)\bigr\}
\]
denote the radius of the momentum support. The proof gives 
$$
\sup_{0\le t\le T}P_f(t)<\infty \quad \text{for~every}\quad T>0.
$$
For the three-dimensional nonrelativistic repulsive Vlasov--Poisson system, the velocity support is uniformly bounded for all time \cite{WangUniformSupport2026}.  It is natural to ask whether
\[
  \sup_{t\ge0}P_f(t)<\infty
\]
also holds for general nonnegative $C_c^1$ data in the relativistic case. For spherically symmetric data, Pankavich proved this bound
in \cite[Lemma~4.1]{Pankavich2021}.
\end{remark}

\begin{remark}
The weak solution constructed in Theorem 1.1 conserves the total energy for every $t\geq0$. The uniform $k$th moment bound with $k>1$ controls the high-momentum tails of the kinetic energy, and the energy identity passes to the limit by standard compactness. This raises a question at the natural energy threshold. Given 
$$
0\leq f_0\in L^1(\mathbb R^6)\cap L^\infty(\mathbb R^6)\quad \text{with}\quad\iint_{\mathbb R^6}\langle p\rangle  f_0(x,p)\,dx\,dp<\infty,
$$
can one construct an energy-conserving global weak solution? If so, is such a solution unique? The critical density estimates in  \cite{WangCriticalDensity2026,WangLocalMoments2026}  do not appear to apply directly at this endpoint.
\end{remark}

\begin{remark}\label{rem:nonrelativistic-moments}
The nonrelativistic Vlasov--Poisson system has the same Coulomb kernel, while the relative velocity of two particles is simply $v-w$. This suggests using the heat kernel at short range and the relative motion of particle pairs at long range to study velocity moments for that system. Write
\[
  M_k^{\rm VP}(t)=\iint_{\mathbb R^6}\langle v\rangle^k
  f(t,x,v)\,dx\,dv.
\]
Given $k>0$ and nonnegative initial data $f_0\in L^1(\mathbb R^6)\cap L^\infty(\mathbb R^6)$ with $M_k^{\rm VP}(0)<\infty$, can these estimates be adapted to construct
a global weak solution of the nonrelativistic system satisfying
\[
  \sup_{0\le t\le T} M_k^{\rm VP}(t)<\infty
  \qquad\text{for every } T>0,
\]
without any additional assumption on the spatial moments of $f_0$? The range $0<k<2$ is of particular interest, since the initial kinetic energy may then be infinite. For earlier results on low velocity moments under additional assumptions, see \cite{Castella1999,ChenZhang2016,ZhangWei2008}.
\end{remark}

The rest of the paper is organized as follows. Section~\ref{sec:short-range} establishes the short-range estimates for the Coulomb force using heat kernel representations and angular averaging. Section~\ref{sec:long-range} develops the long-range estimates based on the relative motion of particle pairs. Section~\ref{sec:moment-propagation} proves the moment propagation estimate for classical solutions by combining these two bounds. For Theorem~\ref{thm:main}, one applies this uniform estimate to the global classical approximations provided by Corollary~\ref{cor:classical} and passes to the weak limit by the standard compactness argument.

\section{Short-range estimates for the Coulomb force}
\label{sec:short-range}

\subsection{Heat kernel estimates}
\label{subsec:heat-kernel}

We begin with the short-range part of the Coulomb force. The main tool is a heat kernel representation of the Coulomb kernel, which allows us to separate different spatial scales while retaining the cancellation of its spatial derivatives. Let
\[
H_\tau(z)=\frac{1}{(4\pi\tau)^{3/2}}
\exp\left(-\frac{|z|^2}{4\tau}\right),
\qquad \tau>0,
\]
be the heat kernel in $\mathbb R^3$. It satisfies
\[
\int_{\mathbb R^3}H_\tau(z)\,dz=1,
\qquad
\partial_\tau H_\tau=\Delta H_\tau.
\]
For $z\neq0$, a direct computation gives
\[
\int_0^\infty H_\tau(z)\,d\tau
=\frac{1}{4\pi|z|}.
\]
Taking the negative gradient on both sides, we obtain
\[
K(z):=\frac{z}{4\pi |z|^3}=-\int_0^\infty\nabla H_\tau(z)\,d\tau.
\]
By $\partial_\tau H_\tau=\Delta H_\tau$ and the product rule,
\[
\partial_\tau(\tau\nabla H_\tau)
=\nabla H_\tau+\tau\nabla\Delta H_\tau.
\]
For fixed $z\neq0$, the boundary terms vanish as $\tau\to0$ and $\tau\to\infty$. Integration by parts in $\tau$ therefore yields
\begin{equation}\label{eq:heat-representation}
K(z)=-\int_0^\infty
\tau\nabla(-\Delta)H_\tau(z)\,d\tau.
\end{equation}

Recall the momentum-dependent distance $d=d(p,q)$ defined in \eqref{eq:pair-distance}. We take $d(p,p)=\infty$. Since the heat kernel $H_\tau$ has spatial scale $\sqrt{\tau}$, we split the heat
integral at $\tau=d^2$ and define
\begin{equation}\label{eq:truncated-kernel}
Z_d(z):=-\int_0^{d^2}
\tau\nabla(-\Delta)H_\tau(z)\,d\tau.
\end{equation}
For $d=\infty$, we set $Z_\infty=K$. Consequently,
\[
K(z)=Z_d(z)+\big(K(z)-Z_d(z)\big).
\]
The kernel $Z_d$ contains the contributions from heat scales smaller than $d$, while the remainder contains the contributions from larger heat scales.

The remainder admits a pointwise bound that will be used to control the long-range part of the Coulomb force.

\begin{lemma}\label{lem:remainder}
For every $d>0$ and $z\in\mathbb R^3\setminus\{0\}$, the kernel
$Z_d$ satisfies
\begin{equation}\label{eq:remainder-estimate}
|K(z)-Z_d(z)|
\leq \frac{C}{(d+|z|)^2}.
\end{equation}
\end{lemma}

\begin{proof}
By the Gaussian scaling property,
\[
H_\tau(z)=\tau^{-3/2}H_1(z/\sqrt{\tau}),
\]
each spatial derivative contributes a factor $\tau^{-1/2}$. Differentiating the Gaussian three times and absorbing the resulting
polynomial factors into the exponential, we obtain
\[
\left|\tau\nabla(-\Delta)H_\tau(z)\right|
\leq C\tau^{-2}
\exp\left(-\frac{|z|^2}{C\tau}\right).
\]
It follows from \eqref{eq:heat-representation} and
\eqref{eq:truncated-kernel} that
\[
\begin{aligned}
|K(z)-Z_d(z)|
&\leq C\int_{d^2}^\infty
\tau^{-2}\exp\left(-\frac{|z|^2}{C\tau}\right)\,d\tau.
\end{aligned}
\]
On the one hand, dropping the exponential gives
\[
\int_{d^2}^\infty\tau^{-2}\,d\tau
=\frac{1}{d^2}.
\]
On the other hand, extending the integral to $(0,\infty)$ and making the change of variables $s=|z|^2/(C\tau)$, we obtain
\[
\int_0^\infty
\tau^{-2}\exp\left(-\frac{|z|^2}{C\tau}\right)\,d\tau
\leq\frac{C}{|z|^2}.
\]
Combining these two bounds yields
\[
\begin{aligned}
|K(z)-Z_d(z)|
\leq C\min\left\{\frac{1}{d^2},
                    \frac{1}{|z|^2}\right\}\leq \frac{C}{(d+|z|)^2}.
\end{aligned}
\]
This completes the proof.
\end{proof}

Recall that $H_\tau=H_{\tau/2}*H_{\tau/2}$. This allows us to split the third derivative in the short-range kernel as
\[
  \partial_i(-\Delta)H_\tau
  =(\partial_i H_{\tau/2})*((-\Delta)H_{\tau/2}).
\]
For $f\in C_c^\infty(\mathbb R^3)$, define
\[
  S(f)(x):=
  \left(
    \int_0^\infty
    \left[
      \tau|(\nabla H_{\tau/2}*f)(x)|^2
      +\tau^2|(\Delta H_{\tau/2}*f)(x)|^2
    \right]\frac{d\tau}{\tau}
  \right)^{1/2}.
\]
The following lemma is a direct consequence of the square-function estimate of Benedek, Calder\'on and Panzone \cite {BenedekCalderonPanzone1962}. 
\begin{lemma}\label{lem:heat-square-function}
For every $1<p<\infty$, there exists a constant $C_p>0$ such that
\begin{equation}\label{eq:heat-square-function}
  \|S(f)\|_{L^p(\mathbb R^3)}
  \le C_p\|f\|_{L^p(\mathbb R^3)}.
\end{equation}
\end{lemma}
 Indeed, with $s=\sqrt{\tau}$, the four kernels in $S(f)$ are the dilates $s^{-3}\phi(\cdot/s)$ of the mean-zero Schwartz functions $\partial_j H_{1/2}$, $1\leq j\leq3$, and $\Delta H_{1/2}$. By density, the estimate extends to every $f\in L^p(\mathbb R^3)$.

\subsection{Angular estimates}
\label{subsec:angular}

Write the momenta as $p=r\omega$ and $q=s\nu$, where $r,s>0$ and $\omega,\nu\in\mathbb S^2$. Set $u=r/\langle r\rangle$ and $v=s/\langle s\rangle$. Then
\[
|\widehat p-\widehat q|^2=(u-v)^2+2uv(1-\omega\cdot\nu).
\]
Recalling the definition of $d(p,q)$, we obtain
\begin{equation}\label{eq:angular-distance}
d(r\omega,s\nu)^{-1}=\varepsilon\langle r\rangle\langle s\rangle(u-v)^2+2\varepsilon rs(1-\omega\cdot\nu).
\end{equation}

\begin{lemma} \label{lem:spherical-cap}
For fixed $r,s>0$, $\omega\in\mathbb S^2$ and $\tau>0$, define $\mathcal C_\tau(\omega)=\{\nu\in\mathbb S^2:\sqrt{\tau}<d(r\omega,s\nu)\}$.
Then
\begin{equation}\label{eq:spherical-cap}
\sigma(\mathcal C_\tau(\omega))\leq\min\left\{1,\frac{1}{4\varepsilon rs\sqrt{\tau}}\right\},
\end{equation}
where $\sigma$ denotes the normalized surface measure on $\mathbb S^2$.
\end{lemma}

\begin{proof}
By \eqref{eq:angular-distance}, the condition $\sqrt{\tau}<d(r\omega,s\nu)$ implies
\[
1-\omega\cdot\nu<\frac{1}{2\varepsilon rs\sqrt{\tau}}-\frac{\langle r\rangle\langle s\rangle(u-v)^2}{2rs}.
\]
Thus $\mathcal C_\tau(\omega)$ is a spherical cap centered at $\omega$, possibly empty or equal to the whole sphere. Recall that a spherical cap on $\mathbb S^2$ of height $b\in[0,2]$ has normalized surface measure $b/2$. Indeed, if $\theta$ denotes the angle from $\omega$, its measure is
\[
\begin{aligned}
\sigma(\mathcal C)
=\frac{1}{4\pi}\int_0^{2\pi}\int_0^{\theta_0}\sin\theta\,d\theta\,d\varphi=\frac{1-\cos\theta_0}{2}=\frac b2.
\end{aligned}
\]
Since the height of $\mathcal C_\tau(\omega)$ is bounded above by $1/(2\varepsilon rs\sqrt{\tau})$, the required spherical cap estimate follows.
\end{proof}

To exploit the spherical cap estimate, for fixed $r,s>0$ we introduce the averaging operator
\begin{equation}\label{eq:cap-operator}
(A_\tau w)(\omega)=\varepsilon rs\sqrt{\tau}\int_{\mathcal C_\tau(\omega)}w(\nu)\,d\sigma(\nu).
\end{equation}
By Lemma \ref{lem:spherical-cap}, this operator satisfies
\begin{equation}\label{eq:cap-mass}
0\leq A_\tau 1\leq\frac14.
\end{equation}
Moreover, its kernel is symmetric in $\omega$ and $\nu$, since $d(r\omega,s\nu)=d(r\nu,s\omega)$. These properties will be used to control the angular averages uniformly over all heat scales.

For a family $v_\tau(x,\nu)$, define its square function by
\[
Q(v)(x,\nu)=\left(\int_0^\infty|v_\tau(x,\nu)|^2\frac{d\tau}{\tau}\right)^{1/2}.
\]
The next estimate is a consequence of the Fefferman--Stein vector-valued maximal
inequality on the sphere (see \cite[Section~2.3]{NarcowichPetrushevWard2006}).
We give a direct proof for the cap averages used here.

\begin{lemma}\label{lem:cap-averaging}
For every $2<p<\infty$, there is a constant $C_p$, independent of $r,s$ and $\varepsilon$, such that
\begin{equation}\label{eq:cap-square-function}
\|Q(A_\tau v_\tau)\|_{L^p(\mathbb R^3\times\mathbb S^2)}
\leq C_p\|Q(v)\|_{L^p(\mathbb R^3\times\mathbb S^2)}.
\end{equation}
\end{lemma}

\begin{proof}
By the Cauchy--Schwarz inequality with respect to the nonnegative kernel of $A_\tau$, we have
\[
|A_\tau v_\tau(\omega)|^2\leq (A_\tau1)(\omega)A_\tau(|v_\tau|^2)(\omega)\leq\frac14A_\tau(|v_\tau|^2)(\omega).
\]
Integrating in $\tau$, we obtain
\[
Q(A_\tau v_\tau)^2\leq\frac14\int_0^\infty A_\tau(|v_\tau|^2)\frac{d\tau}{\tau}.
\]
Let $\phi\geq0$ satisfy $\|\phi\|_{L^{(p/2)'}(\mathbb R^3\times\mathbb S^2)}=1$. By the symmetry of the kernel of $A_\tau$, we have
\[
\int_{\mathbb R^3\times\mathbb S^2}\phi(x,\omega)A_\tau(|v_\tau|^2)(x,\omega)\,dx\,d\sigma(\omega)
=\int_{\mathbb R^3\times\mathbb S^2}|v_\tau(x,\nu)|^2A_\tau\phi(x,\nu)\,dx\,d\sigma(\nu).
\]
For fixed $x$ and $\nu$, the definition of $A_\tau$ and the cap mass bound give
\[
A_\tau\phi(x,\nu)\leq\frac14\frac{1}{\sigma(\mathcal C_\tau(\nu))}\int_{\mathcal C_\tau(\nu)}|\phi(x,\omega)|\,d\sigma(\omega)\leq\frac14M_{\mathbb S^2}\phi(x,\nu),
\]
where the average over an empty cap is taken to be zero and $M_{\mathbb S^2}$ denotes the Hardy--Littlewood maximal operator over spherical caps centered at $\nu$. Thus
\[
\int_{\mathbb R^3\times\mathbb S^2}\phi Q(A_\tau v_\tau)^2\,dx\,d\sigma
\leq C\int_{\mathbb R^3\times\mathbb S^2}M_{\mathbb S^2}\phi\,Q(v)^2\,dx\,d\sigma.
\]
Since $(p/2)'>1$, the Hardy--Littlewood maximal operator on $\mathbb S^2$ is bounded on $L^{(p/2)'}(\mathbb S^2)$. Applying this estimate at each fixed $x$ and integrating in $x$, we obtain
\[
\|M_{\mathbb S^2}\phi\|_{L^{(p/2)'}(\mathbb R^3\times\mathbb S^2)}
\leq C_p\|\phi\|_{L^{(p/2)'}(\mathbb R^3\times\mathbb S^2)}.
\]
By Hölder's inequality,
\[
\int_{\mathbb R^3\times\mathbb S^2}M_{\mathbb S^2}\phi\,Q(v)^2\,dx\,d\sigma
\leq C_p\|\phi\|_{L^{(p/2)'}(\mathbb R^3\times\mathbb S^2)}\|Q(v)^2\|_{L^{p/2}(\mathbb R^3\times\mathbb S^2)}
=C_p\|Q(v)\|_{L^p(\mathbb R^3\times\mathbb S^2)}^2.
\]
Taking the supremum over all admissible $\phi$ and using duality, we obtain the desired square-function bound. 
\end{proof}

The preceding estimates will be used to control the short-range part of the Coulomb force. We first combine Lemma~\ref{lem:heat-square-function} with Lemma~\ref{lem:cap-averaging} to obtain a fixed-radius estimate. We then integrate in the radial variables.

\begin{lemma}\label{lem:fixed-radius-angular}
Let $r,s>0$, $p>2$, and $p'=p/(p-1)$. For bounded functions $h,w$ with compact spatial support and each $i\in\{1,2,3\}$, we have
\begin{equation}\label{eq:fixed-radius-estimate}
\left|\int_{\mathbb R^3\times\mathbb S^2\times\mathbb S^2}h(x,\omega)[Z_{d(r\omega,s\nu)}*w(\cdot,\nu)]_i(x)\,dx\,d\sigma(\omega)d\sigma(\nu)\right|
\leq\frac{C_p}{\varepsilon rs}\|h\|_{L^{p'}(\mathbb R^3\times\mathbb S^2)}\|w\|_{L^p(\mathbb R^3\times\mathbb S^2)}.
\end{equation}
\end{lemma}

\begin{proof}
We first restrict the heat integral defining $Z_d$ to $\ell<\tau<L$, where $0<\ell<L<\infty$. By the heat semigroup property and the evenness of the Gaussian,
\[
-\tau\langle h,\partial_i(-\Delta)H_\tau*w\rangle_x
=\tau^{-1/2}\left\langle\sqrt{\tau}\,\partial_iH_{\tau/2}*h,\tau(-\Delta)H_{\tau/2}*w\right\rangle_x.
\]
Since $d(r\omega,s\nu)$ is independent of the spatial variable, the heat-time restriction can be incorporated into the angular averaging operator $A_\tau$. Thus the truncated pairing is bounded by
\[
\frac{1}{\varepsilon rs}\int_\ell^L\int_{\mathbb R^3\times\mathbb S^2}
\left|\sqrt{\tau}\,\partial_iH_{\tau/2}*h\right|
A_\tau\left(\left|\tau(-\Delta)H_{\tau/2}*w\right|\right)\,dx\,d\sigma(\omega)\frac{d\tau}{\tau}.
\]
By Cauchy--Schwarz in the heat variable and Hölder's inequality in $(x,\omega)$, this is bounded by
\[
\frac{1}{\varepsilon rs}
\left\|\left(\int_\ell^L\tau|\partial_iH_{\tau/2}*h|^2\frac{d\tau}{\tau}\right)^{1/2}\right\|_{L^{p'}(\mathbb R^3\times\mathbb S^2)}
\left\|\left(\int_\ell^L\big[A_\tau\big(\big|\tau(-\Delta)H_{\tau/2}*w\big|\big)\big]^2\frac{d\tau}{\tau}\right)^{1/2}\right\|_{L^p(\mathbb R^3\times\mathbb S^2)}.
\]
The first factor is controlled by Lemma~\ref{lem:heat-square-function}, applied at each fixed direction. For the second, apply Lemma~\ref{lem:cap-averaging} to $|\tau(-\Delta)H_{\tau/2}*w|$ and then use Lemma~\ref{lem:heat-square-function}. The resulting bound is independent of $\ell$ and $L$.

The Gaussian estimate in the proof of Lemma~\ref{lem:remainder} bounds every truncated kernel by $C|z|^{-2}$, uniformly in $\ell$, $L$ and $d$. Since $|z|^{-2}$ is locally integrable in $\mathbb R^3$ and the tests have compact spatial support, dominated convergence as $\ell\downarrow0$ and $L\uparrow\infty$ completes the proof.
\end{proof}

We now restore the radial momentum variables. The fixed-radius estimate controls the angular and spatial integrations, and the remaining radial factors are handled by the momentum moment.

\begin{proposition}\label{prop:short-range}
Let $k\geq1$ and let $f\geq0$ be bounded with compact support in $\mathbb R^6$. For every measurable vector field $g:\mathbb R^3\to\mathbb R^3$ satisfying $|g(x)|\leq1$, we have
\begin{equation}\label{eq:short-range-estimate}
\left|\iint_{\mathbb R^{12}}\langle p\rangle^{k-1}g(x)\cdot Z_{d(p,q)}(x-y)f(x,p)f(y,q)\,dx\,dp\,dy\,dq\right|
\leq\frac{C_k}{\varepsilon}\|f\|_{L^\infty(\mathbb R^6)}M_k(f).
\end{equation}
\end{proposition}

\begin{proof}
Write the momenta as $p=r\omega$ and $q=s\nu$. Set $f_r(x,\omega)=f(x,r\omega)$. Exchange the two particles on $s>r$. By the symmetry of $d$ and the oddness of $Z_d$, the $i$th component now has the factor $\langle r\rangle^{k-1}g_i(x)-\langle s\rangle^{k-1}g_i(y)$ on $s\leq r$. Apply \eqref{eq:fixed-radius-estimate} to the two terms with $(h,w)=(g_i f_r,f_s)$ and $(h,w)=(f_r,g_i f_s)$, respectively. Since $|g_i|\leq1$ and $\langle s\rangle^{k-1}\leq\langle r\rangle^{k-1}$, the left-hand side of \eqref{eq:short-range-estimate} is bounded by
\begin{equation}\label{eq:radial-preestimate}
\frac{C_p}{\varepsilon}\int_0^\infty\int_0^r
\frac{\langle r\rangle^{k-1}}{rs}(4\pi r^3)(4\pi s^3)
\|f_r\|_{L^{p'}(\mathbb R^3\times\mathbb S^2)}
\|f_s\|_{L^p(\mathbb R^3\times\mathbb S^2)}
\,\frac{ds}{s}\frac{dr}{r}.
\end{equation}
Define the radial moment density
\[
A_k(r)=4\pi r^3\langle r\rangle^k\int_{\mathbb R^3\times\mathbb S^2}f_r(x,\omega)\,dx\,d\sigma(\omega),
\qquad
\int_0^\infty A_k(r)\frac{dr}{r}=M_k(f).
\]
Since $0\leq f\leq\|f\|_{L^\infty(\mathbb R^6)}$, for every $1\leq b<\infty$,
\begin{equation}\label{eq:radial-norm}
\|f_r\|_{L^b(\mathbb R^3\times\mathbb S^2)}
\leq\|f\|_{L^\infty(\mathbb R^6)}^{1-1/b}\left(\frac{A_k(r)}{4\pi r^3\langle r\rangle^k}\right)^{1/b}.
\end{equation}
Substituting the radial norm estimate with $b=p'$ and $b=p$ into the fixed-radius bound, the remaining radial coefficient, up to a numerical factor, is
\[
\frac{r^{3/p-1}s^{2-3/p}\langle r\rangle^{k/p-1}}{\langle s\rangle^{k/p}}.
\]
Choose the exponent $p=k+3$. Since $s\leq r$ and $r\mapsto r/\langle r\rangle$ is increasing, this coefficient satisfies
\[
\frac{r^{3/p-1}s^{2-3/p}\langle r\rangle^{k/p-1}}{\langle s\rangle^{k/p}}
=\frac{s}{\langle r\rangle}\left(\frac{s/\langle s\rangle}{r/\langle r\rangle}\right)^{k/p}
\leq\frac{s}{r}.
\]
Consequently, the fixed-radius contribution is bounded by
\[
\frac{C_k\|f\|_{L^\infty(\mathbb R^6)}}{\varepsilon}
\int_0^\infty\int_0^r\frac{s}{r}A_k(r)^{1-1/p}A_k(s)^{1/p}\frac{ds}{s}\frac{dr}{r}.
\]
By the weighted arithmetic--geometric mean inequality,
\[
A_k(r)^{1-1/p}A_k(s)^{1/p}
\leq\left(1-\frac1p\right)A_k(r)+\frac1p A_k(s).
\]
For the first term, we integrate first in $s$ and use $\int_0^r ds/r=1$. For the second term, we change the order of integration and use $\int_s^\infty s\,dr/r^2=1$. The resulting integrals are bounded by a constant multiple of $\int_0^\infty A_k(r)\,dr/r=M_k(f)$. Thus the radial integration is complete.
\end{proof}

\section{Long-range estimates for the Coulomb force}
\label{sec:long-range}

The short-range estimate in Section 2 controls the contribution of the truncated kernel $Z_{d(p,q)}$. We now estimate the remaining part of the Coulomb force, whose kernel is bounded by $(d(p,q)+|x-y|)^{-2}$. The key point is that the relative motion of two particles allows us to control this kernel through a time derivative along their joint characteristics.

For $k\geq1$, define
\[
B_k(s)=\iint_{\mathbb R^6}\langle p\rangle^{k-1}|E(s,x)|f(s,x,p)\,dx\,dp,\qquad I_k(t)=\int_0^tB_k(s)\,ds.
\]
In particular, $B_1(s)=\int_{\mathbb R^3}\rho(s,x)|E(s,x)|\,dx$. We also write $d\mu_s=f(s,x,p)f(s,y,q)\,dx\,dp\,dy\,dq$.

\begin{proposition}\label{prop:long-range}
Let $f$ be a nonnegative classical solution of the repulsive system \eqref{eq:RVP} with compactly supported initial data. For every $k\geq1$, every $\varepsilon>0$, and every $t$ in the interval of classical existence, we have
\begin{equation}\label{eq:lr-long-range}
\mathcal D_k(t):=\int_0^t\iint_{\mathbb R^{12}}\frac{\langle p\rangle^{k-1}}{(d(p,q)+|x-y|)^2}\,d\mu_s\,ds\leq C_k\varepsilon\mathcal E(0)\big(M_k(0)+M_k(t)+I_k(t)\big)+C_k\varepsilon\int_0^tM_k(s)B_1(s)\,ds.
\end{equation}
\end{proposition}

\begin{proof}
\step{1}{Construction of the multiplier.}
Consider two characteristics $(X(s),P(s))$ and $(Y(s),Q(s))$ of system \eqref{eq:RVP}, and write $z=X-Y$. Along these characteristics, $\dot z=\widehat P-\widehat Q$. For fixed momenta $p,q$, differentiating in the direction $\widehat p-\widehat q$ and using the Cauchy--Schwarz inequality gives
\begin{equation}\label{eq:lr-spatial}
(\widehat p-\widehat q)\cdot\nabla_z\frac{(\widehat p-\widehat q)\cdot z}{d(p,q)+|z|}=\frac{|\widehat p-\widehat q|^2}{d(p,q)+|z|}-\frac{((\widehat p-\widehat q)\cdot z)^2}{|z|(d(p,q)+|z|)^2}\geq\frac{d(p,q)|\widehat p-\widehat q|^2}{(d(p,q)+|z|)^2}.
\end{equation}
The formula extends by continuity to $z=0$.
For fixed $d$, the spatial factor is the multiplier in
\cite[Eq.~(2.5)]{GasserJabinPerthame2000} with both parameters equal to one,
evaluated at $x=z/d$ and $v=\widehat p-\widehat q$.
Here the scale $d(p,q)$ varies along the two characteristics. Recall that $d(p,q)^{-1}=\varepsilon\langle p\rangle\langle q\rangle|\widehat p-\widehat q|^2$. For $k\geq1$, introduce
\begin{equation}\label{eq:lr-multiplier}
\Phi(z,p,q)=\varepsilon\langle p\rangle^k\langle q\rangle\frac{(\widehat p-\widehat q)\cdot z}{d(p,q)+|z|}.
\end{equation}
When $p=q$, we define $\Phi=0$. Indeed, the quotient in \eqref{eq:lr-multiplier} can be written as
\[
\frac{(\widehat p-\widehat q)\cdot z}{d(p,q)+|z|}=\frac{\varepsilon\langle p\rangle\langle q\rangle|\widehat p-\widehat q|^2(\widehat p-\widehat q)\cdot z}{1+\varepsilon\langle p\rangle\langle q\rangle|\widehat p-\widehat q|^2|z|}.
\]
This representation shows that $\Phi$ is continuously differentiable also at $p=q$. The spatial derivative estimate and the definition of $d(p,q)$ give
\begin{equation}\label{eq:lr-main}
(\widehat p-\widehat q)\cdot\nabla_z\Phi\geq\frac{\langle p\rangle^{k-1}}{(d(p,q)+|z|)^2},\qquad |\Phi|\leq2\varepsilon\langle p\rangle^k\langle q\rangle.
\end{equation}

\step{2}{Derivative along the characteristics.}
Since $\|D_p\widehat p\|\leq\langle p\rangle^{-1}$ and $\left|\frac{d}{ds}\langle P(s)\rangle\right|\leq|E(s,X(s))|$, with the corresponding estimates for $Q(s)$, we have
\[
\left|\frac{d}{ds}(\widehat P-\widehat Q)\right|\leq\frac{|E(s,X)|}{\langle P\rangle}+\frac{|E(s,Y)|}{\langle Q\rangle}.
\]
Differentiating the momentum weight in \eqref{eq:lr-multiplier} gives
\[
\left|\frac{d}{ds}\big(\varepsilon\langle P\rangle^k\langle Q\rangle\big)\right|\leq C_k\varepsilon\langle P\rangle^k\langle Q\rangle\left(\frac{|E(s,X)|}{\langle P\rangle}+\frac{|E(s,Y)|}{\langle Q\rangle}\right).
\]
Moreover, differentiating the squared relative velocity in the equivalent expression for $\Phi$ and using $|\widehat P-\widehat Q|\leq2$ yields
\[
|\widehat P-\widehat Q|\left|\frac{d}{ds}\big(\varepsilon\langle P\rangle\langle Q\rangle|\widehat P-\widehat Q|^2\big)\right|\leq4\varepsilon\langle P\rangle\langle Q\rangle|\widehat P-\widehat Q|^2\left(\frac{|E(s,X)|}{\langle P\rangle}+\frac{|E(s,Y)|}{\langle Q\rangle}\right).
\]
Differentiating the momentum variables in $\Phi$ with $X-Y$ held fixed and using $\lambda/(1+\lambda)^2\leq1/4$ for $\lambda\geq0$, we obtain
\begin{equation}\label{eq:lr-error}
\left|\frac{d}{ds}\Phi-(\widehat P-\widehat Q)\cdot\nabla_z\Phi\right|\leq C_k\varepsilon\left(\langle P\rangle^{k-1}\langle Q\rangle|E(s,X)|+\langle P\rangle^k|E(s,Y)|\right).
\end{equation}
Combining this estimate with \eqref{eq:lr-main}, we find that along the two characteristics,
\begin{equation}\label{eq:lr-path}
\frac{\langle P\rangle^{k-1}}{(d(P,Q)+|X-Y|)^2}\leq\frac{d}{ds}\Phi+C_k\varepsilon\left(\langle P\rangle^{k-1}\langle Q\rangle|E(s,X)|+\langle P\rangle^k|E(s,Y)|\right).
\end{equation}

\step{3}{Integration over particle pairs.}
The phase-space flow preserves volume, since $\nabla_x\cdot\widehat p+\nabla_p\cdot E=0$, and $f$ is constant along characteristics. Consequently, the pair measure is transported by the two characteristics, and
\[
\int_0^t\int\frac{d}{ds}\Phi\,d\mu_s\,ds=\int_{\mathbb R^{12}}\Phi(x-y,p,q)\,d\mu_t-\int_{\mathbb R^{12}}\Phi(x-y,p,q)\,d\mu_0.
\]
By \eqref{eq:lr-main}, the two endpoint terms are bounded by
\[
\left|\int_{\mathbb R^{12}}\Phi(x-y,p,q)\,d\mu_s\right|\leq2\varepsilon M_k(s)M_1(s),\qquad s=0,t.
\]
Moreover, the two particle integrals factor as
\[
\begin{aligned}
\iint_{\mathbb R^{12}}\langle p\rangle^{k-1}\langle q\rangle|E(s,x)|\,d\mu_s&=M_1(s)B_k(s),\\
\iint_{\mathbb R^{12}}\langle p\rangle^k|E(s,y)|\,d\mu_s&=M_k(s)B_1(s).
\end{aligned}
\]
For the repulsive system, conservation of energy yields $M_1(s)\leq\mathcal E(0)$. Integrating \eqref{eq:lr-path} in time and using the endpoint and factorization estimates gives the asserted long-range bound.
\end{proof}

\section{Moment propagation}
\label{sec:moment-propagation}

We now combine the short-range estimate of Proposition~\ref{prop:short-range} and the long-range estimate of Proposition~\ref{prop:long-range} to prove the propagation of momentum moments for classical solutions. The proof is based on an integral inequality for the moments. We first close the estimate for the first moment and then use it to control every higher moment.

\begin{theorem}\label{thm:classical-moments}
Let $0\leq f_0\in C_c^1(\mathbb R^6)$, and let $[0,T_*)$ be the maximal interval of existence of the corresponding classical solution to the repulsive relativistic Vlasov--Poisson system \eqref{eq:RVP}. For every $k>1$ and $0<T<T_*$, there exists a constant $C_k(f_0,T)>0$ such that
\begin{equation}\label{eq:classical-moment-propagation}
\sup_{0\leq t\leq T}M_k(t)\leq C_k(f_0,T)M_k(0).
\end{equation}
\end{theorem}

\begin{proof}
\step{1}{Combination of the short-range and long-range estimates.}
Recall that $B_k(t)=\iint_{\mathbb R^6}\langle p\rangle^{k-1}|E(t,x)|f(t,x,p)\,dx\,dp$ and $I_k(t)=\int_0^tB_k(s)\,ds$. Along characteristics, we have
\[
\frac{d}{dt}M_k(t)=k\iint_{\mathbb R^6}\langle p\rangle^{k-1}\widehat p\cdot E(t,x)f(t,x,p)\,dx\,dp,
\]
and hence
\begin{equation}\label{eq:moment-variation}
|M_k(t)-M_k(0)|\leq kI_k(t).
\end{equation}
For $0\leq t\leq T$, choose $g(t,x)=E(t,x)/|E(t,x)|$ when $E(t,x)\neq0$ and $g(t,x)=0$ otherwise. By the field representation and the definition of $B_k(t)$,
\[
B_k(t)=\iint_{\mathbb R^{12}}\langle p\rangle^{k-1}g(t,x)\cdot K(x-y)f(t,x,p)f(t,y,q)\,dx\,dp\,dy\,dq.
\]
Using $K=Z_{d(p,q)}+(K-Z_{d(p,q)})$, Proposition~\ref{prop:short-range} controls the short-range part, while the remainder estimate in Lemma~\ref{lem:remainder} and Proposition~\ref{prop:long-range} control the long-range part. Integrating in time, we obtain
\begin{equation}\label{eq:combined-force}
\begin{aligned}
I_k(t)\leq{}C_k\varepsilon\mathcal E(0)\big(M_k(0)+M_k(t)+I_k(t)\big)+C_k\int_0^t\left(\frac{\|f_0\|_{L^\infty(\mathbb R^6)}}{\varepsilon}+\varepsilon B_1(s)\right)M_k(s)\,ds.
\end{aligned}
\end{equation}

\step{2}{Closure of the moment estimates.}
The case $f_0=0$ is immediate. Otherwise $\mathcal E(0)>0$. We first take $k=1$ in \eqref{eq:combined-force}. By conservation of energy, $M_1(t)\leq\mathcal E(0)$. Thus
\[
I_1(t)\leq C_1\varepsilon\mathcal E(0)^2+C_1\varepsilon\mathcal E(0)I_1(t)+\frac{C_1\|f_0\|_{L^\infty(\mathbb R^6)}\mathcal E(0)t}{\varepsilon}+C_1\varepsilon\mathcal E(0)I_1(t).
\]
Choosing $\varepsilon=(4C_1\mathcal E(0))^{-1}$ and absorbing the terms containing $I_1(t)$, we obtain
\begin{equation}\label{eq:first-moment-bound}
I_1(t)\leq C\mathcal E(0)\left(1+\|f_0\|_{L^\infty(\mathbb R^6)}\mathcal E(0)t\right).
\end{equation}
We now fix $k>1$. By \eqref{eq:moment-variation}, $M_k(t)\leq M_k(0)+kI_k(t)$. Substituting this bound into \eqref{eq:combined-force} and choosing $\varepsilon=[2C_k(k+1)\mathcal E(0)]^{-1}$, we absorb the term involving $I_k(t)$ and obtain
\[
I_k(t)\leq C_kM_k(0)+C_k\int_0^t\left(\|f_0\|_{L^\infty(\mathbb R^6)}\mathcal E(0)+\frac{B_1(s)}{\mathcal E(0)}\right)M_k(s)\,ds.
\]
Using \eqref{eq:moment-variation} once more, we find
\[
M_k(t)\leq C_kM_k(0)+C_k\int_0^t\left(\|f_0\|_{L^\infty(\mathbb R^6)}\mathcal E(0)+\frac{B_1(s)}{\mathcal E(0)}\right)M_k(s)\,ds.
\]
By \eqref{eq:first-moment-bound}, the coefficient in the time integral is integrable on every bounded time interval. Gronwall's inequality yields \eqref{eq:classical-moment-propagation} with $C_k(f_0,T)=C_k\exp\!\big(C_k\|f_0\|_{L^\infty(\mathbb R^6)}\mathcal E(0)T\big)$.
\end{proof}

Once Corollary~\ref{cor:classical} is proved, Theorem~\ref{thm:main}
follows by applying the uniform estimate of Theorem~\ref{thm:classical-moments}
to the global classical solutions with smooth, compactly supported initial
data approximating $f_0$ and passing to the weak limit by standard compactness,
as in \cite{ChenChen2019,Pallard2012,WangCriticalDensity2026} for the
nonrelativistic case.

\begin{proof}[Proof of Corollary~\ref{cor:classical}]
Let $[0,T_*)$ be the maximal interval of existence of the unique local classical solution and suppose $T_*<\infty$.
Since $f_0$ is compactly supported, $M_9(0)<\infty$. The bound at the end of the proof of Theorem~\ref{thm:classical-moments} gives $\sup_{t<T_*}M_9(t)<\infty$.
Splitting the momentum integral at a radius $R>0$ gives
\[
 \rho(t,x)\le \tfrac{4\pi}{3}R^3\|f_0\|_{L^\infty(\mathbb R^6)}
              +R^{-9}\int_{\mathbb R^3}\langle p\rangle^9 f(t,x,p)\,dp .
\]
Optimizing in $R$, taking the fourth power and integrating in $x$ gives
$$
\|\rho(t)\|_{L^4(\mathbb R^3)}^4\le C\|f_0\|_{L^\infty(\mathbb R^6)}^3 M_9(t).
$$
By H\"older's inequality and conservation of mass,
\[
 \|E(t)\|_{L^\infty(\mathbb R^3)}
 \le C\big(\|\rho(t)\|_{L^4(\mathbb R^3)}+\|f_0\|_{L^1(\mathbb R^6)}\big).
\]
Thus $\sup_{t<T_*}\|E(t)\|_{L^\infty(\mathbb R^3)}<\infty$.
Along every characteristic issuing from the initial support,
$$
|P(t)|\le |P(0)|+\int_0^t\|E(s)\|_{L^\infty(\mathbb R^3)}\,ds.
$$
The momentum support therefore stays bounded up to $T_*$.
The momentum-support continuation criterion recalled in \cite[Section~4]{HadzicRein2007} extends the solution beyond $T_*$, a contradiction.
Uniqueness follows from local uniqueness.
\end{proof}

\begin{proof}[Proof of Corollary~\ref{cor:generic-uniqueness}]
We follow the dense-set argument of Saint-Raymond~\cite{SaintRaymond2002}. Equip $X_k$ with the weighted $L^1$ metric
\[
d_k(f_0,g_0)
:=\iint_{\mathbb R^6}\langle p\rangle^k
|f_0(x,p)-g_0(x,p)|\,dx\,dp.
\]

Let $g_0\in C_c^1(\mathbb R^6)$ be nonnegative, and let $g$ be the global classical solution given by Corollary~\ref{cor:classical}. On each finite interval $[0,T]$, the support of $g$ stays in a compact
subset of $\mathbb R^6$. Hence
\[
\int_{\mathbb R^3}|\nabla_p g|\,dp
\in L^1\bigl(0,T;L^2(\mathbb R^3)\cap L^4(\mathbb R^3)\bigr).
\]
The $L^1$ stability estimate of Leopold and Saffirio~\cite{LeopoldSaffirio2023} therefore gives
\[
\operatorname*{ess\,sup}_{0<t<T}
\|f(t)-g(t)\|_{L^1(\mathbb R^6)}
\leq C(g_0,T)\|f_0-g_0\|_{L^1(\mathbb R^6)}
\]
for every weak solution $f$ in the class of Theorem~\ref{thm:main} with initial datum $f_0$. Here $C(g_0,T)\geq 1$ is independent of $f$.

For each integer $n\geq 1$, let $O_n$ be the union, over all nonnegative $g_0\in C_c^1(\mathbb R^6)$, of the open $d_k$-balls with center $g_0$ and radius $1/(nC(g_0,n))$. Set
\[
\mathcal G_k:=\bigcap_{n=1}^{\infty}O_n.
\]
Every nonnegative $C_c^1$ datum belongs to each $O_n$. Since these data are dense in $X_k$, the set $\mathcal G_k$ is a dense $G_\delta$ subset of $X_k$. Moreover, any bounded $f_0\in X_k$ can be approximated in $d_k$, by cutoff and mollification, by nonnegative $C_c^1$ data whose $L^\infty$ norms do not exceed $\|f_0\|_{L^\infty}$. Thus the intersection of $\mathcal G_k$ with each $L^\infty$-norm sublevel of $X_k$ is dense in that sublevel.

Now fix $f_0\in\mathcal G_k\cap L^\infty(\mathbb R^6)$. Existence follows from Theorem~\ref{thm:main}. Let $f_1$ and $f_2$ be two global weak solutions in the class of that theorem with initial datum $f_0$. Fix $T>0$. For every integer $n>T$, the inclusion $f_0\in O_n$ gives a nonnegative $g_{0,n}\in C_c^1(\mathbb R^6)$
such that
\[
d_k(f_0,g_{0,n})<\frac{1}{nC(g_{0,n},n)}.
\]
Applying the stability estimate on $[0,n]$ to $f_1$ and $f_2$ with the same classical solution issued from $g_{0,n}$, we obtain
\[
\operatorname*{ess\,sup}_{0<t<T}
\|f_1(t)-f_2(t)\|_{L^1(\mathbb R^6)}
\leq 2C(g_{0,n},n)\|f_0-g_{0,n}\|_{L^1(\mathbb R^6)}
\leq 2C(g_{0,n},n)d_k(f_0,g_{0,n})
<\frac{2}{n}.
\]
Letting $n\to\infty$ gives $f_1(t)=f_2(t)$ for almost every$t\in[0,T]$. By weak-$*$ continuity in time, equality holds for every $t\in[0,T]$. Since $T$ was arbitrary, the solution is unique.
\end{proof}

\begin{samepage}

\nopagebreak[4]
\noindent\textbf{Data/Code Availability.} The manuscript has no associated data or code.
\quad\\

\nopagebreak[4]
\noindent\textbf{Conflict of interest.} The author declares that he has no conflict of interest.
\quad\\

\nopagebreak[4]
\noindent\textbf{AI Declaration.} The author used OpenAI's ChatGPT (GPT-5.6 Sol and GPT-6) to polish the language, check grammar, and help revise parts of the proofs. The author has reviewed the manuscript and takes full responsibility for the manuscript.

\end{samepage}

\end{document}